\documentclass[reqno]{amsart}
\usepackage{amssymb, amsmath, amsthm, amscd, mathrsfs}

\usepackage{color}
\usepackage{paralist}
\usepackage{cite}
\usepackage{bigints}
\usepackage{dsfont}
\usepackage{empheq}
\usepackage{amssymb}
\usepackage{cases}
\usepackage{enumitem}
\allowdisplaybreaks

\usepackage{caption}
\usepackage{booktabs}

\usepackage{float}
\usepackage[ruled,vlined,linesnumbered,noresetcount]{algorithm2e}

\usepackage{hyperref}

\theoremstyle{plain}
\numberwithin{equation}{section}
\newtheorem{theorem}{Theorem}[section]
\newtheorem{prop}[theorem]{Proposition}
\newtheorem{lemma}[theorem]{Lemma}
\newtheorem{corollary}[theorem]{Corollary}
\theoremstyle{remark}
\newtheorem{remark}[theorem]{Remark}

\newcommand{\R}{\mathbb R}
\newcommand{\om}{\omega}
\newcommand{\Om}{\Omega}
\usepackage{dsfont}
\usepackage{xcolor}
\newcommand{\indic}{\mathds{1}_{\om}}
\newcommand{\ph}{\varphi}
\newcommand{\La}{\Lambda}
\newcommand{\Op}{\mathcal L}
\newcommand{\cP}{\mathcal P}
\newcommand{\cH}{\mathcal H}
\newcommand{\cB}{\mathcal B}
\newcommand{\cG}{\mathcal G}
\newcommand{\cW}{\mathcal W}
\newcommand{\diver}{\operatorname{div}}

\newcommand{\dd}{\,\mathrm d}
\newcommand{\doi}[1]{\href{https://doi.org/#1}{doi:\nolinkurl{#1}}}

\newcommand{\grad}{\nabla}
\newcommand{\IQ}{\iint_Q}
\newcommand{\IS}{\iint_\Sigma}

\newcommand{\calD}{\mathcal D}
\newcommand{\clOm}{\overline{\Omega}}
\title[Null controllability at critical logarithmic growth] 
      {Null controllability of the semilinear heat equation at the critical logarithmic growth}

\author[S. E. Chorfi]{Salah-Eddine Chorfi$^{1}$}
\author[F. Et-tahri]{Fouad Et-tahri$^{1}$}
\author[L. Maniar]{Lahcen Maniar$^{1,2}$
\NoCaseChange{%
\\\\
\normalfont\small
$^1$~Cadi Ayyad University, UCA, Faculty of Sciences Semlalia, Laboratory of Mathematics, Modeling and Automatic Systems, B.P. 2390, Marrakesh, Morocco\\
\texttt{s.chorfi@uca.ac.ma},\;\texttt{f.ettahri@uca.ac.ma},\;\texttt{maniar@uca.ac.ma}\\
$^2$~University Mohammed VI Polytechnic (Um6p), Vanguard Center, Benguerir, Morocco\\
\texttt{Lahcen.Maniar@um6p.ma}
}
}

\makeatletter 
\@namedef{subjclassname@2020}{%
  \textup{2020} Mathematics Subject Classification}
\makeatother


\begin{document}

\begin{abstract}
We consider the heat equation with homogeneous Dirichlet boundary
conditions and nonlinearity \(K y\log^2(2+|y|)\) on a bounded
\(C^4\) domain. For every real \(K\) and every \(T>0\), each bounded
initial datum \(y_0\) can be driven to zero at time \(T\) by a
bounded internal control acting in any prescribed nonempty open
subset of the domain. We bound the \(L^\infty\) norms of the
control and the state explicitly in terms of \(T\) and \(\|y_0\|_\infty\).
The key step is a Carleman estimate for a potential quadratic in
the large parameter. Normalizing the phase at the midpoint of a
short time interval allows us to absorb the spatial terms involving
the potential by choosing the spatial parameter first.
We extend the result to a class of time- and space-dependent
logarithmic profiles. For \(L^2\) initial data we obtain the
corresponding bound for the control alone. For \(K>0\), the logarithmic
exponent \(2\) is sharp if the domain contains an open ball
disjoint from the closure of the control region.
\end{abstract}

\maketitle

\section{Introduction and main result}\label{sec:intro}

Let \(\Om\) be a bounded connected open subset of \(\R^n\), \(n\ge1\),
with \(C^4\) boundary, and let \(\om\) be a nonempty open subset of
\(\Om\). Given \(T>0\), set \(Q_T=(0,T)\times\Om\) and
\(Q_{T,\om}=(0,T)\times\om\). Consider the system
\begin{equation}\label{eq:main}
 \begin{cases}
 y_t-\Delta y+f(y)=u\indic &\text{in }Q_T,\\
 y=0 &\text{on }(0,T)\times\partial\Om,\\
 y(0)=y_0 &\text{in }\Om.
 \end{cases}
\end{equation}
Here \(y=y(t,x)\) is the state and \(u=u(t,x)\) is the control.
The latter is extended by zero outside \(\om\). We consider the question
of small-time global null controllability of semilinear heat equations.
We assume that \(f:\R\to\R\) is locally Lipschitz
and \(f(0)=0\). All functions are real-valued.
We say that the system \eqref{eq:main} is small-time globally null
controllable in \(L^\infty(\Om)\) if, for every \(T>0\)
and every \(y_0\in L^\infty(\Om)\), there exists a control
\(u\in L^\infty((0,T)\times\om)\) such that the corresponding weak
solution \(y\) exists on the whole interval \([0,T]\),
belongs to \(L^\infty(Q_T)\), and satisfies
\(y(T,\cdot)=0\) in \(L^2(\Om)\). For bounded data, a weak solution is a function
\[
 y\in C([0,T];L^2(\Om))\cap L^2(0,T;H_0^1(\Om))\cap L^\infty(Q_T),
\]
with \(y_t\in L^2(0,T;H^{-1}(\Om))\) and \(y(0)=y_0\) in \(L^2(\Om)\)
such that, for almost every \(t\) and every \(\zeta\in H_0^1(\Om)\),
\[
 \langle y_t(t),\zeta\rangle_{H^{-1}(\Om),H_0^1(\Om)}+\int_\Om\nabla y\cdot\nabla\zeta
          +\int_\Om f(y)\zeta=\int_\om u\zeta .
\]
For brevity, integration measures are omitted whenever
they are clear from the context.

Note that the condition \(y\in C([0,T];L^2(\Om))\)
in the above definition follows from the regularity
\(y\in L^2(0,T;H_0^1(\Om))\) and
\(y_t\in L^2(0,T;H^{-1}(\Om))\); see, e.g., Lions and Magenes \cite{LM}.

Let \(d\) be the difference of two solutions with the same
initial datum and control. Testing the difference equation with
\(d\) and using the energy identity (\cite[Lions--Magenes]{LM}) gives
\[
 \frac12\frac{\mathrm d}{\mathrm dt}\|d(t)\|_{L^2(\Om)}^2
 +\|\nabla d(t)\|_{L^2(\Om)}^2
 \le L\|d(t)\|_{L^2(\Om)}^2
 \quad\text{for a.e. }t,
\]
where \(L\) is a Lipschitz constant for \(f\) on the common bounded
range of the solutions. Uniqueness follows from Gronwall's lemma.
For \(L^2\) initial data, we use the solution class of
Corollary~\ref{cor:l2}.

\begin{theorem}\label{th:main}
Let \(K\in\R\) and
\begin{equation}\label{eq:f}
 f(r)=K r\log^2(2+|r|).
\end{equation}
Then \eqref{eq:main} is small-time globally null controllable in $L^\infty(\Om)$.
Moreover, one can choose the
control and the corresponding solution so that
\begin{equation}\label{eq:cost}
 \|u\|_{L^\infty(Q_{T,\om})}+\|y\|_{L^\infty(Q_T)}
 \le \exp\!\left[C\left(1+T^{-1}+(\log M)^{4/3}\right)\right],
\end{equation}
where \(C\) depends only on \(\Om,\om\) and \(|K|\) and \(M=2+\|y_0\|_{L^\infty(\Om)}\).
\end{theorem}

The sign of \(K\) deserves some attention. When \(K<0\), solutions
of the uncontrolled equation may blow up. Thus, the control has to
prevent blow-up as well as drive the state to rest. When \(K>0\),
dissipation ensures global existence. However, strong absorption can
also limit the influence of the control outside \(\om\).

To see the blow-up assertion, take a nonnegative initial datum $y_0$ and normalize the
positive first Dirichlet eigenfunction \(e_1\) by \(\int_\Om e_1=1\).
For \(K<0\) and \(u=0\), comparison and Jensen's inequality for the convex
function \(r\mapsto r\log^2(2+r)\) on \([0,\infty)\) give
\[
  a'\ge-\mu_1 a+|K|a\log^2(2+a),\qquad a=\int_\Om y e_1 ,
\]
where \(\mu_1\) is the corresponding eigenvalue. If \(a(0)\ge2\)
and \(|K|\log^2(2+a(0))\ge 2\mu_1\),
then \(a(t)\ge a(0)\) and
\(a'\ge (|K|/2)a\log^2(2+a)\) throughout the interval of
existence. Since \(\int_2^\infty (r\log^2 r)^{-1}\dd r<\infty\)
and \(a(t)\le\|y(t)\|_\infty\), comparison with the scalar
equation gives finite-time blow-up.
For \(K>0\), the functions
\(\pm(\|y_0\|_\infty+t\|u\|_\infty)\) are respectively a
supersolution and a subsolution. On any finite interval one can
first truncate \(f\) outside the range of these barriers and then
use comparison to remove the truncation.

Fern\'andez-Cara \cite[Theorem~2.1]{FC} proved null controllability
for \(y_0\in C(\overline\Om)\) when \(f\) is locally Lipschitz,
\(f(0)=0\) and
\[
 \lim_{|r|\to\infty}\frac{f(r)}{r\log|r|}=0 .
\]
To describe the subsequent developments, consider the family
\begin{equation}\label{eq:family}
 f_p(r)=K r\log^p(2+|r|),\qquad p>1 .
\end{equation}
For locally Lipschitz \(f\) with \(f(0)=0\), Fern\'andez-Cara
and Zuazua \cite[Theorem~1.2]{FZ} obtained null controllability
for \(L^2\) initial data under a derivative bound and the growth condition
\(f(r)=o(|r|\log^{3/2}|r|)\) as \(|r|\to\infty\).
The zero solution supplies the required global bounded trajectory.
Their counterexample for \(p>2\) uses the even function
\(\int_0^{|r|}\log^p(1+\sigma)\dd\sigma\)
\cite[Remark~1.1]{FZ}. They raised the
question of null controllability for nonlinearities with
growth of order \(|r|\log^p(1+|r|)\) in the range
\(3/2\le p\le2\).
For the family \eqref{eq:family}, Le Balc'h
\cite[Theorem~1.1]{LB} recently established small-time
global null controllability for \(1<p<2\) and every
\(K\in\R\), leaving open the limiting case \(p=2\)
\cite[Section~1.2]{LB}.
Theorem~\ref{th:main} resolves this endpoint case for every \(K\in\R\).

For \(p>2\) and \(K>0\), small-time global null controllability
fails whenever \(\Om\setminus\overline\om\) contains a ball.
In Section~\ref{sec:sharp}, we adapt the comparison argument of
Ani\c ta and Tataru \cite{AT} to \eqref{eq:family}. Neither this
argument nor the even counterexample in \cite{FZ} settles the case
\(p>2,\ K<0\) for the odd family.

In a related direction, L\"u and Wang
\cite[Theorem~1.2]{LW2026} recently established small-time
global exact controllability to bounded trajectories for the
one-dimensional heat equation with a cubic source term and
a Dirichlet control acting at one endpoint. Their approach
relies on the analysis of nodal intervals and comparison
arguments. A common difficulty with the case \(K<0\)
considered here is the prevention of finite-time blow-up
for large initial data.

\subsection*{The main difficulty}
Following Le Balc'h \cite[Section~1.3]{LB}, we write the state as
\(y=b+w\), where \(b\) is a cutoff of the uncontrolled solution
and \(w\) vanishes at both time endpoints. The Carleman weight
\(R=e^{s\ph}\) sets the scale of the correction \(w\). We use it
to prescribe the potential in the linear equation for \(w\),
\begin{equation}\label{eq:choice}
 a_s=K(\log R)_+^2=K s^2\ph_+^2,\qquad r_+=\max(r,0).
\end{equation}

For a fixed phase and time interval, the proof in \cite{LB}
for \(1<p<2\) uses the two asymptotic comparisons
\[
 s^{p/2}=o(s),\qquad s^{p-1}\log s=o(s^{3/2})
 \qquad(s\to\infty).
\]
The second compares the nonlinear remainder with the gain in the
linear control estimate and still holds at \(p=2\). The first
arises from estimating the potential and its spatial derivatives
by global norms in the Carleman estimate of \cite{ZZ}. For example,
the term \(\|\nabla a_s\|_\infty^{1/2}\) can be of order \(s\)
at \(p=2\). Increasing \(s\) alone then gives no small factor
for arbitrary \(K\).

To handle this term we retain the spatial dependence of \(a_s\)
in the commutator. On a short interval \((0,\tau)\) we take
\[
 \theta=\frac{\tau^2}{4t(\tau-t)},\qquad
 \xi=\theta e^{\lambda\psi},\qquad
 \ph=\xi-D(\theta-1),\qquad D=2\max_{\overline\Om}e^{\lambda\psi},
\]
where \(\psi\) satisfies \eqref{eq:psi}. Since \(\theta\ge1\), we have
\(\ph_+\le\xi\). Outside a ball \(\om_0\Subset\om\) the leading
positive term is bounded below by \(c s^3\lambda^4\xi^3\).
The spatial terms involving the potential are bounded in modulus
by \(C_0|K|s^3\lambda^2\xi^3\), with \(c,C_0\) independent of
\(\lambda\). This pointwise comparison allows us to choose
\(\lambda\) first. We then take \(s\tau\) large to control the
remaining terms, including \((a_s)_t\). The same normalization
makes \(\ph\) uniformly positive near \(t=\tau/2\), where we
cut off the uncontrolled solution.

Section~\ref{sec:carl} proves the Carleman estimate.
Section~\ref{sec:lin} constructs a linear control for an equation
with a source by the weighted duality method of \cite{ELM,LB}.
In Section~\ref{sec:nonlin} we estimate the interaction of \(b\)
and \(w\) and track its dependence on the initial datum to obtain
\eqref{eq:cost}. Section~\ref{sec:extension} treats variable
coefficients and \(L^2\) initial data. Section~\ref{sec:sharp}
proves sharpness for the dissipative sign under the geometric
condition stated above.

\section{A Carleman inequality at the critical growth}\label{sec:carl}

In Sections~\ref{sec:carl}--\ref{sec:nonlin}, we work on a time
interval \((0,\tau)\) with \(0<\tau\le1\). Set
\(Q=(0,\tau)\times\Om\), \(Q_\om=(0,\tau)\times\om\) and
\(\Sigma=(0,\tau)\times\partial\Om\). We write \(\nu\) for the
exterior unit normal. Unless otherwise indicated, norms and
integrals of space-time functions are taken on \(Q\), and spatial
norms are taken on \(\Om\). The restriction \(\tau\le1\) ensures
\(s\ge1\) when \(s\tau\ge1\) and gives uniform short-time heat
kernel bounds. For arbitrary \(T>0\), we choose \(\tau\) by
\eqref{eq:tau} and extend the controlled solution by zero after \(\tau\).

Fix an open ball \(\om_0\Subset\om\) and a function
\(\psi\in C^4(\overline\Om)\) such that
\begin{equation}\label{eq:psi}
 \psi>0\ \text{in }\Om,\qquad
 \psi=0\ \text{on }\partial\Om,\qquad
 |\nabla\psi|\ge b_0>0\ \text{on }\overline\Om\setminus\om_0 .
\end{equation}
We can use the classical construction of Fursikov and Imanuvilov
\cite[Chapter~I, Lemma~1.1]{FI}, who state their lemma for a
\(C^2\) weight. Here we use a $C^4$ function because
\(\Delta^2\ph\) occurs in \eqref{eq:identity}. Since the tangential derivatives vanish on the
boundary and \(\psi>0\) inside,
\(\partial_\nu\psi=-|\nabla\psi|\le-b_0\) on \(\partial\Om\).

For \(\lambda\ge1\) and \(s\ge1\) introduce
\begin{align}
 \theta(t)&=\frac{\tau^2}{4t(\tau-t)},&
 E(x)&=e^{\lambda\psi(x)},&
 D&=2\max_{\overline\Om}E,\label{eq:weights1}\\
 \xi&=\theta E,&
 \ph&=\xi-D(\theta-1),&
 \La&=s\theta,\qquad R=e^{s\ph}.\label{eq:weights2}
\end{align}
Notice that
\begin{equation}\label{eq:pointwise}
 \theta\ge1,\qquad
 \ph_+\le E\le\xi,\qquad
 \ph\le D-\tfrac D2\theta,\qquad
 \ph(\tau/2,x)=E(x)\ge1.
\end{equation}
We record two properties used after the Carleman estimate.
The first locates the cutoff of the uncontrolled solution.
For fixed \(\lambda\) there is a \(\delta\in(0,1/4)\), independent
of \(\tau\), such that
\begin{equation}\label{eq:middle}
 \ph\ge\tfrac12\quad\text{on }I_\tau\times\overline\Om,\qquad
 I_\tau=\big[(\tfrac12-\delta)\tau,(\tfrac12+\delta)\tau\big].
\end{equation}
Indeed, with \(r=t/\tau-1/2\) we have
\(\ph=(E-4Dr^2)/(1-4r^2)\), so \(\delta=1/(4\sqrt D)\) works.
The second property controls weighted products near the endpoints.
By \eqref{eq:pointwise}, for any fixed \(k\ge0\),
\begin{equation}\label{eq:flat}
 R\La^k\le e^{Ds}\La^k e^{-D\La/2}\le C_{k,\lambda}e^{Ds}.
\end{equation}
For \(k=0\) take \(C_{0,\lambda}=1\). For \(k>0\) one may take
\[
 C_{k,\lambda}=\sup_{r\ge0}r^k e^{-Dr/2}
 =\left(\frac{2k}{eD}\right)^k
 =\left(\frac{k}{e}\right)^k e^{-k\lambda\max_{\overline\Om}\psi}.
\]
Thus \(C_{k,\lambda}\) is independent of \(s,\tau\). For fixed
\(s,\tau\), the first inequality in \eqref{eq:flat} also shows
that \(R\La^k\to0\) uniformly in \(x\) at both time endpoints.

With \(a_s\) as in \eqref{eq:choice}, let
\[
 \Op_s=\partial_t-\Delta+a_s,\qquad
 \cP_s z=R\Op_s^*(R^{-1}z),\qquad
 \Op_s^*=-\partial_t-\Delta+a_s .
\]
Let \(\mathcal D=C_c^\infty((0,\tau);H^2(\Om)\cap H_0^1(\Om))\).
By elliptic regularity, the spatial space is the domain of the
Dirichlet Laplacian. In particular, this class permits the
eigenfunction tests used in Section~\ref{sec:lin}.

\begin{prop}\label{prop:carl}
There is a \(\lambda_0\ge1\) depending only on \(\Om,\om,|K|\)
with the following property. For every \(\lambda\ge\lambda_0\)
there are constants \(c_*\ge1\) and \(C>0\), depending only on
\(\Om,\om,|K|\) and \(\lambda\), such that for all
\(0<\tau\le1\), \(s\ge c_*/\tau\) and \(z\in\mathcal D\),
\begin{equation}\label{eq:carl}
 \iint_Q\big(\La|\nabla z|^2+\La^3|z|^2\big)
 \le C\left(\iint_Q|\cP_s z|^2
 +\iint_{Q_{\om}}\La^3|z|^2\right).
\end{equation}
\end{prop}

\begin{proof}
We first establish an identity for the conjugated operator. We then
estimate the terms of order $s^3$ before fixing $\lambda$. This order
of the estimates is important since some of the other constants may
depend exponentially on $\lambda$.

\smallskip
\noindent\emph{\textbf{Step 1: Conjugation and integration by parts.}}
A direct computation gives
\begin{align*}
 -R\partial_t(R^{-1}z)&=-z_t+s\ph_tz,\\
 -R\Delta(R^{-1}z)&=-\Delta z+2s\grad\ph\cdot\grad z
        +s\Delta\ph\,z-s^2|\grad\ph|^2z.
\end{align*}
Putting $V=s\ph_t-s^2|\grad\ph|^2+Ks^2\ph_+^2$, we write $P_sz=Az+Bz$,
where
\begin{equation}\label{eq:split}
 Az=-\Delta z+Vz,\qquad Bz=-z_t+2s\grad\ph\cdot\grad z+s\Delta\ph\,z.
\end{equation}
We denote by $(\cdot,\cdot)$ the inner product in $L^2(Q)$. We claim that
\begin{equation}\label{eq:identity}
 \begin{aligned}
 2(Az,Bz)
 &=4s\IQ D^2\ph(\grad z,\grad z)+\IQ Fz^2
       -2s\IS\partial_\nu\ph\,|\partial_\nu z|^2,\\
 F&=-s\Delta^2\ph+V_t-2s\grad\ph\cdot\grad V.
 \end{aligned}
\end{equation}
Here $D^2\ph$ denotes the Hessian with respect to $x$.

We give the details of the computation. Since $z$ vanishes near $t=0$
and $t=\tau$, integration by parts gives
\[
 2(-\Delta z,-z_t)=-\int_0^\tau\frac{\mathrm d}{\mathrm dt}
       \|\grad z(t)\|_{L^2(\Om)}^2\dd t=0,\qquad
 2(Vz,-z_t)=\IQ V_tz^2.
\]
For the transport term, we use the pointwise identity
\[
 \grad z\cdot\grad(\grad\ph\cdot\grad z)
 =D^2\ph(\grad z,\grad z)+\tfrac12\grad\ph\cdot\grad(|\grad z|^2).
\]
Since $\grad z=(\partial_\nu z)\nu$ on the boundary, Green's formula yields
\begin{align*}
 2(-\Delta z,2s\grad\ph\cdot\grad z)
 &=4s\IQ D^2\ph(\grad z,\grad z)
    +2s\IQ\grad\ph\cdot\grad(|\grad z|^2)\\
 &\quad-4s\IS\partial_\nu\ph\,|\partial_\nu z|^2\\
 &=4s\IQ D^2\ph(\grad z,\grad z)-2s\IQ\Delta\ph\,|\grad z|^2\\
 &\quad-2s\IS\partial_\nu\ph\,|\partial_\nu z|^2.
\end{align*}
On the other hand, since $z=0$ on $\Sigma$,
\begin{align*}
 2(-\Delta z,s\Delta\ph\,z)
 &=2s\IQ\Delta\ph\,|\grad z|^2+s\IQ\grad\Delta\ph\cdot\grad(z^2)\\
 &=2s\IQ\Delta\ph\,|\grad z|^2-s\IQ\Delta^2\ph\,z^2.
\end{align*}
The two integrals containing $\Delta\ph\,|\grad z|^2$ cancel. Finally,
\begin{align*}
 2(Vz,2s\grad\ph\cdot\grad z)
 &=2s\IQ V\grad\ph\cdot\grad(z^2)\\
 &=-2s\IQ(\grad V\cdot\grad\ph+V\Delta\ph)z^2,\\
 2(Vz,s\Delta\ph\,z)&=2s\IQ V\Delta\ph\,z^2.
\end{align*}
Adding these equalities proves \eqref{eq:identity}. The boundary term
has a favorable sign since $\partial_\nu\ph=\lambda\xi\partial_\nu\psi<0$
on $\Sigma$. The integrations by parts are valid for $z\in\calD$.
In particular, $|\grad z|^2\in W^{1,1}(\Om)$ at each time, and its
boundary trace is obtained by $H^2$ approximation and convergence of the
gradient traces in $L^2(\partial\Om)$.

\smallskip
\noindent\emph{\textbf{Step 2: Estimate of the gradient.}}
Since $\theta$ depends only on $t$, we have
\begin{equation}\label{eq:hess}
 \grad\ph=\lambda\xi\grad\psi,\qquad
 D^2\ph=\lambda^2\xi\,\grad\psi\otimes\grad\psi+\lambda\xi D^2\psi.
\end{equation}
Recall that $(a\otimes a)v=(a\cdot v)a$ for $a,v\in\R^n$. Set
\[
 M_1=\max_{\clOm}|\grad\psi|,\qquad
 M_2=\max_{x\in\clOm}\sup_{|v|=1}|D^2\psi(x)v|,\qquad
 m_0=1+4M_2,\qquad \mu=m_0s\lambda\xi.
\]
For every $v\in\R^n$, it follows from \eqref{eq:hess} that
\begin{align*}
 (4sD^2\ph+\mu I)v\cdot v
 &=4s\lambda^2\xi|\grad\psi\cdot v|^2
    +s\lambda\xi\bigl(4D^2\psi(v,v)+m_0|v|^2\bigr)\\
 &\ge s\lambda\xi(m_0-4M_2)|v|^2=s\lambda\xi|v|^2.
\end{align*}
Thus $4sD^2\ph+\mu I\ge s\lambda\xi I$ in the sense of quadratic forms.

To introduce the term $\mu|\grad z|^2$, we multiply $Az$ by $\mu z$
and integrate over $Q$. Since $z=0$ on $\Sigma$, we obtain
\begin{align*}
 (Az,\mu z)
 &=\IQ\mu|\grad z|^2+\frac12\IQ\grad\mu\cdot\grad(z^2)+\IQ\mu Vz^2\\
 &=\IQ\mu|\grad z|^2+\IQ\left(\mu V-\tfrac12\Delta\mu\right)z^2.
\end{align*}
Consequently,
\[
 -\IQ\mu|\grad z|^2
 \ge-\tfrac12\|Az\|_2^2+
 \IQ\left(\mu V-\tfrac12\Delta\mu-\tfrac12\mu^2\right)z^2,
\]
where we have used Young's inequality for $(Az,\mu z)$. Combining this
with \eqref{eq:identity} and
$\|P_sz\|_2^2=\|Az\|_2^2+\|Bz\|_2^2+2(Az,Bz)$, we deduce that
\begin{equation}\label{eq:basic}
 \begin{aligned}
 \|P_sz\|_2^2&\ge\tfrac12\|Az\|_2^2+\|Bz\|_2^2
       +\IQ s\lambda\xi|\grad z|^2+\IQ Hz^2,\\
 H&=F+\mu V-\tfrac12\Delta\mu-\tfrac12\mu^2.
 \end{aligned}
\end{equation}

\smallskip
\noindent\emph{\textbf{Step 3: The terms of order $s^3$.}}
Since $r\mapsto r_+^2$ is of class $C^1$ with derivative $2r_+$,
\begin{align*}
 V_t&=s\ph_{tt}-2s^2\grad\ph\cdot\grad\ph_t+2Ks^2\ph_+\ph_t,\\
 \grad V&=s\grad\ph_t-2s^2D^2\ph\,\grad\ph+2Ks^2\ph_+\grad\ph.
\end{align*}
Substituting these expressions into \eqref{eq:identity} gives
\begin{equation}\label{eq:F}
 \begin{aligned}
 F={}&4s^3D^2\ph(\grad\ph,\grad\ph)-4Ks^3\ph_+|\grad\ph|^2\\
 &+s(\ph_{tt}-\Delta^2\ph)-4s^2\grad\ph\cdot\grad\ph_t
       +2Ks^2\ph_+\ph_t.
 \end{aligned}
\end{equation}
We write $H=H_3+H_{\rm rem}$, where $H_3$ is the sum of the terms
of order $s^3$. In view of \eqref{eq:hess}, the first line of
\eqref{eq:F}, divided by $s^3\xi^3$, is equal to
\begin{equation}\label{eq:cubicF}
 4\lambda^4|\grad\psi|^4+4\lambda^3D^2\psi(\grad\psi,\grad\psi)
 -4K\lambda^2\frac{\ph_+}{\xi}|\grad\psi|^2.
\end{equation}
The contribution of $\mu V$ to $H_3$, divided by the same factor, is
\[
 m_0\lambda\left(-\lambda^2|\grad\psi|^2
                   +K\frac{\ph_+^2}{\xi^2}\right).
\]
Using $0\le\ph_+/\xi\le1$, we infer that
\begin{align*}
 \frac{H_3}{s^3\xi^3}
 &\ge4\lambda^4|\grad\psi|^4
   -(4M_2+m_0)M_1^2\lambda^3
   -|K|(4M_1^2\lambda^2+m_0\lambda).
\end{align*}
In particular, since $\lambda\ge1$, we obtain
\begin{equation}\label{eq:cubic}
 H_3\ge s^3\xi^3\left[4\lambda^4|\grad\psi|^4
             -C_0\bigl(\lambda^3+|K|\lambda^2\bigr)\right],
\end{equation}
where one may take $C_0=(4M_2+m_0)M_1^2+4M_1^2+m_0$.
The constant $C_0$ is independent of $\lambda$, $s$, $\tau$ and $K$.
This is precisely where the estimate $\ph_+\le\xi$ is used.

\smallskip
\noindent\emph{\textbf{Step 4: Estimate of the remaining terms.}}
By \eqref{eq:basic} and \eqref{eq:F}, we have
\[
 H_{\rm rem}
 =s(\ph_{tt}-\Delta^2\ph)-4s^2\grad\ph\cdot\grad\ph_t
   +2Ks^2\ph_+\ph_t+\mu s\ph_t-\tfrac12\Delta\mu-\tfrac12\mu^2.
\]
We first compute the time derivatives. Differentiating $\theta$ in
\eqref{eq:weights1}, we get
\[
 \theta'=\frac{4(2t-\tau)}{\tau^2}\theta^2,\qquad
 \theta''=\frac{8}{\tau^2}\theta^2+
          \frac{32(2t-\tau)^2}{\tau^4}\theta^3
          =\frac{32\theta^3-24\theta^2}{\tau^2}.
\]
The last identity follows from $(2t-\tau)^2=\tau^2(1-1/\theta)$.
In particular,
\[
 |\theta'|\le\frac4\tau\theta^2,\qquad
 0<\theta''\le\frac{32}{\tau^2}\theta^3.
\]
Since $\ph_t=(E-D)\theta'$, $\grad\ph_t=\lambda E\theta'\grad\psi$
and $\ph_{tt}=(E-D)\theta''$, we obtain
\[
 |\ph_t|\le\frac{4D}{\tau}\xi^2,\qquad
 |\grad\ph_t|\le\frac{4\lambda M_1}{\tau}\xi^2,\qquad
 |\ph_{tt}|\le\frac{32D}{\tau^2}\xi^3.
\]
For the spatial derivatives, put
$g_\lambda=\lambda\Delta\psi+\lambda^2|\grad\psi|^2$. We have
$\Delta\ph=\Delta\xi=\xi g_\lambda$. Applying the Laplacian once more
gives
\[
 \Delta^2\ph=\xi\bigl(g_\lambda^2+
 2\lambda\grad\psi\cdot\grad g_\lambda+\Delta g_\lambda\bigr),
 \qquad \Delta\mu=m_0s\lambda\xi g_\lambda.
\]
As $\psi\in C^4(\clOm)$, it follows that
$|\Delta^2\ph|\le C\lambda^4\xi$ and
$|\Delta\mu|\le Cs\lambda^3\xi$, with $C$ independent of $\lambda$.

We now estimate each group of terms. Using $\ph_+\le\xi$, we find
\begin{align*}
 s|\ph_{tt}|&\le C_\lambda\,s\xi^3/\tau^2,\\
 4s^2|\grad\ph\cdot\grad\ph_t|+2|K|s^2\ph_+|\ph_t|+\mu s|\ph_t|
 &\le C_{\lambda,K}\,s^2\xi^3/\tau,\\
 s|\Delta^2\ph|+\tfrac12|\Delta\mu|&\le C_\lambda\,s\xi,\\
 \tfrac12\mu^2&\le C_\lambda\,s^2\xi^2.
\end{align*}
Since $0<\tau\le1$ and $\xi\ge1$, we have
\[
 s\xi\le\frac{s^3\xi^3}{(s\tau)^2},\qquad
 s^2\xi^2\le\frac{s^3\xi^3}{s\tau}.
\]
In particular, the term $s\Delta^2\ph$ is controlled by the first
of these inequalities. We conclude that
\begin{equation}\label{eq:rem}
 |H_{\rm rem}|\le C_{\lambda,K}\,s^3\xi^3
       \left(\frac1{s\tau}+\frac1{(s\tau)^2}\right).
\end{equation}
The constant $C_{\lambda,K}$ in \eqref{eq:rem} may grow exponentially
with $\lambda$ through $D$. We shall use this bound only after choosing
$\lambda$ in \eqref{eq:cubic}.

\smallskip
\noindent\emph{\textbf{Step 5: Choice of the parameters and conclusion.}}
We first choose $\lambda_0$ such that
\[
 \lambda_0\ge
 \max\!\left\{1,\frac{C_0}{b_0^4},
                   \left(\frac{C_0|K|}{b_0^4}\right)^{1/2}\right\}.
\]
Then $C_0(\lambda^3+|K|\lambda^2)\le2b_0^4\lambda^4$ for every
$\lambda\ge\lambda_0$. By \eqref{eq:psi} and \eqref{eq:cubic}, we get
\[
 H_3\ge 2b_0^4\lambda^4s^3\xi^3
       \quad\text{in }(0,\tau)\times(\Om\setminus\omega_0).
\]
Fix such a $\lambda$. Since $r^{-1}+r^{-2}\le2/r$ for $r\ge1$, it is
sufficient to take
\[
 c_*=\max\!\left\{1,\frac{2C_{\lambda,K}}{b_0^4\lambda^4}\right\},
 \qquad s\ge\frac{c_*}{\tau}.
\]
Indeed, \eqref{eq:rem} then implies
$|H_{\rm rem}|\le b_0^4\lambda^4s^3\xi^3$ throughout $Q$. Hence
$H\ge b_0^4\lambda^4s^3\xi^3$ outside $(0,\tau)\times\omega_0$.
Inside this cylinder, \eqref{eq:cubic} and \eqref{eq:rem} give
$H\ge-3b_0^4\lambda^4s^3\xi^3$. We have therefore proved that
\[
 H\ge b_0^4\lambda^4s^3\xi^3
-4b_0^4\lambda^4\mathds{1}_{\omega_0}s^3\xi^3\quad\text{in }Q.
\]
Substituting into \eqref{eq:basic} and dropping the nonnegative terms
involving $Az$ and $Bz$, we obtain
\[
 \IQ\bigl(s\lambda\xi|\grad z|^2+b_0^4\lambda^4s^3\xi^3|z|^2\bigr)
 \le\|P_sz\|_2^2+
 4b_0^4\lambda^4\iint_{(0,\tau)\times\omega_0}s^3\xi^3|z|^2.
\]
Finally, $\La\le s\xi\le\|E\|_\infty\La$ and $\omega_0\subset\omega$.
This proves \eqref{eq:carl}.
\end{proof}

\begin{remark}\label{rem:shift}
Adding a constant to $\ph$ leaves its derivatives unchanged, but modifies
the potential $Ks^2\ph_+^2$. The choice of the constant $D$ in
$\ph=\theta(E-D)+D$ gives both $\ph_+\le\xi$ and \eqref{eq:middle}.
Notice also that $c_*$ depends on the chosen value of $\lambda$.
Once $\lambda=\lambda_0$ is fixed, the estimate is uniform with respect
to $0<\tau\le1$ and $s\tau\ge c_*$.
\end{remark}

\section{A weighted control problem with a source}\label{sec:lin}

In this section and Section~\ref{sec:nonlin}, we fix
\(\lambda=\lambda_0\) as in Proposition~\ref{prop:carl} and take
\(0<\tau\le1\), \(s\ge c_*/\tau\). The constants in the weighted
estimates \eqref{eq:l2} and \eqref{eq:linf} then depend only on
\(\Om,\om,|K|\). We prove compactness for each fixed pair \(s,\tau\).

Let \(J\) be the least integer strictly greater than \((n+2)/2\)
and set \(m=4J\). Recalling that \(\La=s\theta\), we define
for \(G\in L^2(Q)\)
\[
 \mathcal N_s(G)=\|G\|_2+\|\La^{-m}G\|_\infty ,
\]
where the second term may be infinite.
\begin{prop}\label{prop:linear}
There is a linear map \(G\mapsto(w,h)\), defined for \(G\in L^2(Q)\),
with
\[
 w\in H^1(0,\tau;L^2(\Om))\cap
 L^2(0,\tau;H^2(\Om)\cap H_0^1(\Om)),\qquad h\in L^2(Q_\om),
\]
such that
\begin{equation}\label{eq:lin}
 \begin{cases}
 w_t-\Delta w+a_sw=RG+h\indic &\text{in }Q,\\
 w=0 &\text{on }\Sigma,\\
 w(0)=w(\tau)=0 &\text{in }\Om,
 \end{cases}
\end{equation}
and
\begin{equation}\label{eq:l2}
 \|w/R\|_2+\|h/(R\La^{3/2})\|_{L^2(Q_\om)}
 \le Cs^{-3/2}\|G\|_2.
\end{equation}
For each fixed \(s,\tau\) the map \(\cW_s:G\mapsto w\) is compact
from \(L^2(Q)\) to itself. Moreover, if \(\mathcal N_s(G)<\infty\),
\begin{equation}\label{eq:linf}
 \left\|\frac{w}{R\La^m}\right\|_\infty+
 \left\|\frac{h}{R\La^{m+3}}\right\|_{L^\infty(Q_\om)}
 \le Cs^{-3/2}\mathcal N_s(G).
\end{equation}
The constants in \eqref{eq:l2} and \eqref{eq:linf} are independent
of \(s\) and \(\tau\).
\end{prop}

The remainder of this section is devoted to the proof of
Proposition~\ref{prop:linear}. We first construct the state and
control, derive \eqref{eq:l2}, and prove compactness. We then obtain
\eqref{eq:linf} by a bootstrap argument.

\subsection{The variational problem}

Consider the Hilbert space \(\cH_s\) obtained by completing \(\mathcal D\)
for the norm
\[
 \|q\|_{\cH_s}^2=\|\cP_s q\|_2^2+\iint_{Q_\om}\La^3|q|^2 .
\]
By Proposition~\ref{prop:carl},
\begin{equation}\label{eq:embed}
 s^{3/2}\|q\|_2+\|\La^{1/2}\nabla q\|_2
      \le C\|q\|_{\cH_s}.
\end{equation}
In particular, the completion is realized in \(L^2(0,\tau;H_0^1(\Om))\).
Indeed, the limit of \(\cP_s q_j\) for a Cauchy sequence is determined
by its distributional limit on the open cylinder, and the same holds
for \(\La^{3/2}q_j\) on \(Q_\om\).

Given \(G\in L^2(Q)\), let \(p\in\cH_s\) be the unique solution of
\begin{equation}\label{eq:var}
 \iint_Q\cP_s p\,\cP_s q+\iint_{Q_\om}\La^3 p q
      =\iint_Q Gq\qquad(q\in\cH_s).
\end{equation}
It exists by \eqref{eq:embed} and the Riesz representation theorem.
Taking \(q=p\) we get
\begin{equation}\label{eq:dual}
 \|p\|_{\cH_s}\le Cs^{-3/2}\|G\|_2.
\end{equation}
Define
\begin{equation}\label{eq:defw}
 Z=\cP_s p,\qquad w=RZ,\qquad h=-R\La^3p\big|_{Q_\om}.
\end{equation}
This proves \eqref{eq:l2}. In particular, \(w,h\) are square integrable
by \eqref{eq:flat}.

Let \(v\in C^\infty([0,\tau];H^2(\Om)\cap H_0^1(\Om))\), with no
restriction on its endpoint values. To see that \(Rv\in\cH_s\), put
\(d_t=\min(t,\tau-t)\). Choose a smooth time cutoff
\(0\le\chi_\varepsilon\le1\) equal to zero for \(d_t\le\varepsilon\)
and to one for \(d_t\ge2\varepsilon\), with
\(|\chi_\varepsilon'|\le C/\varepsilon\).
On every closed interior time interval, \(R\) is smooth in time
with values in \(W^{2,\infty}(\Om)\). Thus
\(q_\varepsilon=\chi_\varepsilon Rv\in\mathcal D\), and
\[
 \cP_s q_\varepsilon
    =\chi_\varepsilon R\Op_s^*v-\chi_\varepsilon' Rv .
\]
Since \(\La\ge s\tau/(4d_t)\), \eqref{eq:flat} with \(k=2\)
gives \(\varepsilon^{-1}R\le C_{s,\tau}\varepsilon\) on the
support of \(\chi_\varepsilon'\). The last term therefore tends
to zero in \(L^2(Q)\). By \eqref{eq:flat} and dominated convergence
the first term tends to \(R\Op_s^*v\) in \(L^2(Q)\), and
\(\La^{3/2}q_\varepsilon\to\La^{3/2}Rv\) in \(L^2(Q_\om)\).
Passing to the limit in \eqref{eq:var} gives
\begin{equation}\label{eq:transp}
 \iint_Q w(-v_t-\Delta v+a_sv)=\iint_Q (RG+\indic h)v .
\end{equation}

Let \((e_j)\) be an orthonormal basis of Dirichlet eigenfunctions
of \(-\Delta\) in \(L^2(\Om)\), with eigenvalues \(\mu_j\) in
nondecreasing order. Set \(F_0=RG+\indic h-a_sw\), which belongs
to \(L^2(Q)\) since \(\|a_s\|_\infty\le |K|s^2\|E\|_\infty^2\).
Write \(w_j\) and \((F_0)_j\) for the coefficients of \(w\)
and \(F_0\) in this basis. Testing \eqref{eq:transp} with
\(v=\gamma e_j\), first for \(\gamma\in C_c^\infty(0,\tau)\),
gives \(w_j'=(F_0)_j-\mu_j w_j\in L^2(0,\tau)\). Integrating by
parts for \(\gamma\in C^\infty([0,\tau])\) with independently
prescribed endpoint values then yields
\[
 w_j'+\mu_j w_j=(F_0)_j,\qquad w_j(0)=w_j(\tau)=0 .
\]
Squaring the equation, integrating and summing gives
\[
 \sum_j\int_0^\tau\big(|w_j'|^2+\mu_j^2|w_j|^2\big)\dd t
 =\|F_0\|_2^2 .
\]
Consequently \(w\) is the Dirichlet solution of \eqref{eq:lin} with
\(w_t,\Delta w\in L^2(Q)\). For fixed \(s,\tau\), we have
\(\|F_0\|_2\le C_{s,\tau}\|G\|_2\). The squared \(L^2(Q)\) norm
of the tail after mode \(N\) is at most
\(\mu_{N+1}^{-2}\|F_0\|_2^2\), which tends to zero uniformly
for \(G\) in bounded subsets of \(L^2(Q)\). Compactness of
\(\cW_s\) follows from \(H^1(0,\tau)\Subset L^2(0,\tau)\)
for each finite set of coefficients.

\subsection{Bounded controls}

We give the argument since the power of \(s\) in \eqref{eq:linf}
and the uniformity for small \(\tau\) are useful below. We use the
following elementary regularizing estimate.

\begin{lemma}\label{lem:heat}
Let \(2\le q<r\le\infty\), with \(1/q-1/r<1/(n+2)\). For \(F_1\in L^q(Q;\R^n)\) and \(F_2\in L^q(Q)\), the energy solution of
\[
 v_t-\Delta v=\diver F_1+F_2,\qquad v|_\Sigma=0,\qquad v(0)=0
\]
satisfies
\begin{equation}\label{eq:heatsmooth}
 \|v\|_r\le C_{q,r}\big(\|F_1\|_q+\|F_2\|_q\big)
\end{equation}
uniformly for \(0<\tau\le1\). The analogous inequality holds for the
backward equation with zero terminal datum.
\end{lemma}

\begin{proof}
For \(0<t\le1\) the Dirichlet heat kernel \(k\) satisfies
\[
 |k(t,x,y)|+\sqrt{t}\,|\nabla_y k(t,x,y)|
       \le C t^{-n/2}\exp(-c|x-y|^2/t)
\]
by the classical Gaussian bounds, see e.g.\ \cite[Theorem~3.1]{EO}. Take the identity coefficient matrix and zero potential. The exponential time factor in that theorem is bounded for \(t\le1\).
In dimension one, these bounds also follow by reflection on the interval.
Integrating the divergence term by parts and extending the data by
zero, we can dominate the solution by a convolution in space and time
with kernel \(C\mathds1_{0<t<1}\,t^{-(n+1)/2}\exp(-c|x|^2/t)\)
applied to \(|F_1|+|F_2|\). This kernel belongs to \(L^a\) for
\(1\le a<(n+2)/(n+1)\). Young's inequality with
\(1/a=1+1/r-1/q\) proves the assertion, first for smooth data and
then by approximation. Reversal of time proves the last statement.
\end{proof}

\begin{proof}[Proof of \eqref{eq:linf}]
We improve the integrability of the state and the adjoint variable
simultaneously, as in \cite[Appendix~A]{LB}. It is convenient to use
the variables \(Z,p\) directly. Equations \eqref{eq:split},
\eqref{eq:var} and \eqref{eq:defw} give, in distributions in \(Q\),
\begin{equation}\label{eq:pair}
 \begin{aligned}
 Z_t-\Delta Z
   &=2s\diver(Z\nabla\ph)-(s\Delta\ph+V)Z+G-\indic\La^3p,\\
 -p_t-\Delta p
   &=-2s\diver(p\nabla\ph)+(s\Delta\ph-V)p+Z.
 \end{aligned}
\end{equation}
Indeed, the first equation is \(\cP_s^* Z=G-\indic\La^3p\)
and the second is \(\cP_s p=Z\). On any interval
\(I\Subset(0,\tau)\), we have \(Z,p\in L^2(I;H_0^1(\Om))\)
by \(Z=w/R\), the regularity of \(w\) and \eqref{eq:embed}.
Equation \eqref{eq:pair} gives \(Z_t,p_t\in L^2(I;H^{-1}(\Om))\).
Thus the cutoff products below are energy solutions with zero
time data, without any assumption on the endpoint traces of
\(Z,p\). We have
\begin{equation}\label{eq:coef}
 s|\nabla\ph|+s|\Delta\ph|+|\La'/\La|\le C\La,\qquad
 |V|\le C\La^2,
\end{equation}
where we have used \(s\tau\ge1\) to estimate the time derivatives.

Let \(1/q_j=(1-j/J)/2\), \(0\le j\le J\), and put
\[
 U_j=\|\La^{-4j}Z\|_{q_j}+\|\La^{-4j}p\|_{q_j}.
\]
By \eqref{eq:embed} and \eqref{eq:dual},
\(U_0\le Cs^{-3/2}\|G\|_2\). Also, by interpolation,
\begin{equation}\label{eq:interpol}
 \|\La^{-4j}G\|_{q_j}
 \le\|G\|_2^{1-j/J}\|\La^{-m}G\|_\infty^{j/J}
 \le\mathcal N_s(G)
\end{equation}
with the evident interpretation at \(j=0,J\).

Assume \(j<J\). To avoid any assumption on the time traces of \(Z,p\),
let \(\chi_\varepsilon\) be a cutoff as in the proof of
\eqref{eq:transp}, with \(\varepsilon<\tau/8\). On the support of
its derivative,
\[
 |\chi_\varepsilon'|\le C/\varepsilon\le C\La,
\]
since \(\theta\ge \tau/(4\min(t,\tau-t))\) and \(s\tau\ge1\).
Multiply the two unknowns in \eqref{eq:pair} by
\(\chi_\varepsilon\La^{-4(j+1)}\). This factor commutes with the
spatial derivatives. In the two resulting equations, the sum of the
absolute values of the vector fields inside the divergences and of
the scalar sources is bounded by
\[
 C_j\La^{-4(j+1)}
 \left(\La^3(|Z|+|p|)+|G|\right).
\]
This follows from \eqref{eq:coef}, including the derivative of the
time multiplier. Both new unknowns vanish near the time endpoints.
In the \(L^{q_j}\) bound for the data, the coupled terms have factor \(\La^{-4j}\La^{-1}\), and the source has factor
\(\La^{-4j}\La^{-4}\). Thus the interpolation index for \(G\) is \(j\).
Applying Lemma~\ref{lem:heat} and using \(\La\ge s\) and
\eqref{eq:interpol}, we obtain, on letting \(\varepsilon\downarrow0\),
\begin{equation}\label{eq:iterate}
 U_{j+1}\le C_j\big(s^{-1}U_j+s^{-4}\mathcal N_s(G)\big).
\end{equation}
Here \(1/q_j-1/q_{j+1}=1/(2J)<1/(n+2)\). At the last step the
bound holds on every interior strip with the same constant and
hence on the whole cylinder. Induction gives
\(U_J\le Cs^{-3/2}\mathcal N_s(G)\). In view of \eqref{eq:defw}
and \(m=4J\), this proves \eqref{eq:linf} and concludes the proof
of Proposition~\ref{prop:linear}.
\end{proof}

\section{The nonlinear control problem}\label{sec:nonlin}
The nonlinear argument follows the strategy developed
by Le Balc'h \cite[Sections~4--5]{LB}. We adapt this
strategy to the critical exponent \(p=2\), keeping track
of the dependence of the estimates on the final time
and the initial datum to obtain
\eqref{eq:cost}.

The construction will take place on a time interval whose length
is allowed to depend on the initial datum. This is particularly
useful when \(K<0\).

\subsection{A reference trajectory}

With \(M=2+\|y_0\|_\infty\) set
\begin{equation}\label{eq:tau}
 \ell=\log M,\qquad
 \tau=\big(1+T^{-1}+2|K|\ell\big)^{-1}.
\end{equation}
In particular, \(\tau<\min(1,T)\). The uncontrolled equation has
a solution \(Y\) on \([0,\tau]\) satisfying
\begin{equation}\label{eq:boundY}
 2+|Y(t,x)|\le \exp\left(\frac{\ell}{1-|K|\ell t}\right)\le M^2.
\end{equation}
In fact the middle function \(d(t)\) solves
\(d'=|K|d\log^2d\), \(d(0)=M\). Thus \(d-2\) and \(-(d-2)\)
are respectively a super- and a subsolution. One may first truncate
\(f\) by constants outside \([-M^2,M^2]\), solve the globally
Lipschitz problem, and use comparison to remove the truncation.
For example, the residual of the upper barrier in the original
equation is at least \(2|K|\log^2 d\). The boundary inequalities hold
since \(d\ge2\), and the lower barrier follows by oddness.

Let \(\chi\) be smooth, equal to one before \(I_\tau\) and zero after
\(I_\tau\), with \(0\le\chi\le1\) and \(|\chi'|\le C/\tau\).
The function \(b=\chi Y\) satisfies
\begin{equation}\label{eq:b}
 b_t-\Delta b+f(b)=g,\qquad
 g=\chi'Y+f(\chi Y)-\chi f(Y).
\end{equation}
It starts at \(y_0\) and vanishes near \(t=\tau\). The support of \(g\)
is contained in \(I_\tau\times\overline\Om\). By \eqref{eq:middle}
and \eqref{eq:boundY},
\begin{equation}\label{eq:g}
 \|g/R\|_\infty\le C e^{-s/2}M^2(\tau^{-1}+\ell^2).
\end{equation}
We shall take
\begin{equation}\label{eq:s}
 s=A_0\big(\tau^{-1}+\ell^{4/3}\big)
\end{equation}
with \(A_0\) sufficiently large depending only on \(\Om,\om,|K|\).
In particular, \(s\tau\ge c_*\) and the right-hand side of
\eqref{eq:g} is at most one. Indeed \(\ell\le 1+\ell^{4/3}\),
so \(2\ell\le s/4\) for \(A_0\) large enough and the polynomial
factor is bounded by \(C(s+s^{3/2})\).

\subsection{The nonlinear source}

We look for \(y=b+w\). In order to use \eqref{eq:lin}, the source
has to satisfy
\begin{equation}\label{eq:nonlinsource}
 G=\cG_s(w),\qquad
 \cG_s(v)=\frac{a_s v-f(b+v)+f(b)-g}{R}.
\end{equation}
Consider the subset of \(L^2(Q)\) given by
\begin{equation}\label{eq:ball}
 \cB_s=\left\{v:\ \|v/R\|_2\le1,\quad |v|\le R\La^m
                          \ \text{a.e. in }Q\right\}.
\end{equation}

\begin{lemma}\label{lem:source}
For \(v\in\cB_s\) and \(s\) as in \eqref{eq:s},
\begin{equation}\label{eq:boundsource}
 \mathcal N_s(\cG_s(v))\le C\big(s\log(2+s)+\ell^2\big),
\end{equation}
with a constant independent of \(y_0,T\) and \(A_0\) above the
threshold already fixed.
\end{lemma}

\begin{proof}
We first separate the contribution of the initial datum. All constants in this proof may depend on the geometry and on
\(|K|\), with \(\lambda\) already fixed.

To obtain an explicit estimate of the control cost,
we refine the interaction estimate used in
\cite[Lemma~4.3]{LB}. In particular, we exploit the
logarithmic growth of the derivative of \(f\) to
control the dependence on the reference trajectory.

For all
\(b,v\in\R\),
\begin{equation}\label{eq:interaction}
 |f(b+v)-f(b)-f(v)|\le C|v|\log^2(2+|b|).
\end{equation}
Indeed, \(|f'(r)|\le C\log^2(2+|r|)\). If \(|v|\le |b|\),
apply the mean value theorem to both \(f(b+v)-f(b)\) and
\(f(v)-f(0)\) on \([-2|b|,2|b|]\), using \(f(0)=0\).
If \(|v|>|b|>0\), interchange \(b\) and \(v\) to obtain the upper
bound \(C|b|\log^2(2+|v|)\). Writing \(a=|v|/|b|\), we use
\[
 \log(2+|v|)\le\log(2+|b|)+\log a,\qquad
 \sup_{a\ge1}a^{-1}\log^2a<\infty .
\]
This proves \eqref{eq:interaction}. The case \(b=0\) is immediate.
In view of \eqref{eq:boundY}, the contribution of \eqref{eq:interaction}
after division by \(R\) is at most \(C\ell^2|v/R|\).

Put \(z=v/R\), \(L=(\log R)_+\), and \(L_1=\log(2+R|z|)\). The remaining
nonlinear term, divided by \(R\), has absolute value
\[
 |K|\,|z|\,|L-L_1|\,(L+L_1).
\]
For \(R\ge1\) one has \(\theta\le2\) by \eqref{eq:pointwise}, so
\(|z|\le(2s)^m\) and
\[
 L_1-L=\log(2/R+|z|).
\]
Its positive part is bounded by \(C\log(2+s)\). Its negative part,
multiplied by \(|z|\), is bounded by \(1/e\), since
\(r\log(1/r)\le1/e\) for \(0<r\le1\).
For \(R<1\), \(L=0\) and
\[
 R|z|\le s^m e^\ph\theta^m
 \le s^m\sup_{\theta\ge1}\theta^m e^{D-D\theta/2}\le Cs^m.
\]
It follows in both cases that
\[
 L+L_1\le Cs,\qquad
 |z|\,|L-L_1|\le C\big(1+|z|\log(2+s)\big).
\]
Here \(L\le s\max E\). For \(R\ge1\) the positive part bound controls
\(L_1\) from above, and for \(R<1\) we have \(L_1\le C\log(2+s)\).
In particular, no pointwise bound on \(\log|z|\) near zero is needed.
Combining the preceding bounds with \eqref{eq:interaction}
and \eqref{eq:g}, and recalling that
\(\|g/R\|_\infty\le1\), we obtain
\[
 |\cG_s(v)|
 \le 1+C\ell^2|z|
      +Cs\big(1+|z|\log(2+s)\big).
\]
Since \(s\ge1\), it follows that
\begin{equation}\label{eq:pointsource}
 |\cG_s(v)|\le C\left[s+
                 \big(s\log(2+s)+\ell^2\big)|z|\right].
\end{equation}
Taking the \(L^2(Q)\) norm and using
\(|Q|\le|\Om|\) and \(\|z\|_2\le1\), we obtain
\[
 \|\cG_s(v)\|_2\le C\big(s\log(2+s)+\ell^2\big).
\]
Similarly, multiplying \eqref{eq:pointsource} by
\(\La^{-m}\) and using \(\La\ge s\ge1\) and
\(\|\La^{-m}z\|_\infty\le1\), we obtain
\[
 \|\La^{-m}\cG_s(v)\|_\infty
 \le C\big(s\log(2+s)+\ell^2\big).
\]
Combining these two estimates proves
\eqref{eq:boundsource}.
\end{proof}

\subsection{The fixed point}

For \(v\in\cB_s\), let \((w,h)\) be the pair given by
Proposition~\ref{prop:linear} for \(G=\cG_s(v)\). We seek a fixed
point only for the state, so we set
\(\mathcal T_s(v)=w=\cW_s(\cG_s(v))\).
By Proposition~\ref{prop:linear} and Lemma~\ref{lem:source},
\begin{align}
 \left\|\frac{w}{R}\right\|_2+
 \left\|\frac{w}{R\La^m}\right\|_\infty+
 \left\|\frac{h}{R\La^{m+3}}\right\|_{L^\infty(Q_\om)}
 &\le C\left(\frac{\log(2+s)}{\sqrt{s}}+
                \frac{\ell^2}{s^{3/2}}\right).
 \label{eq:gain}
\end{align}
By \eqref{eq:s}, \(s\ge A_0\) and
\(\ell^2/s^{3/2}\le A_0^{-3/2}\). Since
\(\log(2+s)/\sqrt{s}\to0\) as \(s\to\infty\), we can choose
\(A_0\) large enough, independently of \(T,y_0\), that the earlier
requirements on \(A_0\) hold and the right-hand side of
\eqref{eq:gain} is at most one. Hence
\(\mathcal T_s(\cB_s)\subset\cB_s\).

We apply Schauder's theorem in the unweighted space \(L^2(Q)\).
The set \(\cB_s\) is nonempty, convex and bounded for fixed \(s,\tau\),
by \eqref{eq:flat}. It is closed by almost everywhere subsequential
convergence and Fatou's lemma. The image of \(\cB_s\) is relatively
compact in \(L^2(Q)\) by \eqref{eq:boundsource} and Proposition~\ref{prop:linear}.

To check continuity, take \(v_j\to v\) in \(L^2(Q)\) with \(v_j\in\cB_s\).
The sources \(\cG_s(v_j)\) are bounded in \(L^2(Q)\). On each interval
\([\varepsilon,\tau-\varepsilon]\), \(R^{-1}\) is bounded and \(f\)
is Lipschitz on the common bounded range of the arguments. Hence
the sources converge strongly in \(L^2\) there. By density of test functions
supported away from the time endpoints, they converge weakly to
\(\cG_s(v)\) in \(L^2(Q)\). Compactness of the linear map \(\cW_s\)
gives strong convergence of \(\mathcal T_s(v_j)\).

Schauder's theorem now gives \(w=\mathcal T_s(w)\). Let \(h\)
be the associated control. Substituting \eqref{eq:nonlinsource}
into \eqref{eq:lin} and adding \eqref{eq:b} yields
\[
 \begin{gathered}
 (b+w)_t-\Delta(b+w)+f(b+w)=h\indic,\\
 (b+w)(0)=y_0,\qquad (b+w)(\tau)=0 .
 \end{gathered}
\]
Set \(y=b+w\) and \(u=h\) up to time \(\tau\), and extend both
by zero to \(T\). The truncated equation for \(Y\) and
Proposition~\ref{prop:linear} give the stated energy regularity
on \([0,\tau]\). By \eqref{eq:flat}, \eqref{eq:boundY} and
\eqref{eq:gain}, both \(y\) and \(u\) are bounded.
Since \(y(\tau)=0\) in \(L^2(\Om)\) and \(f(0)=0\), the extended
pair satisfies the weak equation on \((0,T)\), with
\(y_t\in L^2(0,T;H^{-1}(\Om))\).

Finally, \eqref{eq:flat}, \eqref{eq:boundY} and \eqref{eq:gain} give
\[
 \|y\|_{L^\infty(Q_T)}+\|u\|_{L^\infty(Q_{T,\om})}
     \le M^2+C e^{Ds}.
\]
Since \(s\le C(1+T^{-1}+\ell^{4/3})\), we obtain \eqref{eq:cost}.
This completes the proof of Theorem~\ref{th:main}. \hfill\(\square\)

\section{Two extensions}\label{sec:extension}

\subsection{Variable coefficients}
The estimate of the reference solution uses the growth of the
nonlinearity. The commutator and the nonlinear remainder also
involve derivatives of its logarithmic profile. This observation
leads to the following extension at the limiting power, in the
spirit of \cite[Sections~6.2--6.3]{LB}.

\begin{corollary}\label{cor:general}
In \eqref{eq:main} replace \(f(y)\) by
\[
 f(t,x,y)=y\,\Phi\big(t,x,\log(2+|y|)\big).
\]
Let \(\Phi\) be real and \(C^1\) on
\([0,T]\times\overline\Om\times[0,\infty)\). Assume that, for some
\(H_0>0\) and all \(t,x,r\) in this set,
\begin{equation}\label{eq:profile}
 |\Phi|+|\partial_t\Phi|+|\nabla_x\Phi|
       \le H_0(1+r)^2,\qquad
 |\partial_r\Phi|\le H_0(1+r).
\end{equation}
Then the conclusion of Theorem~\ref{th:main} holds with \(C\)
depending only on \(\Om,\om,H_0\). In particular, one may replace
\(K\) in \eqref{eq:f} by any real
\(K\in C^1([0,T]\times\overline\Om)\) by taking
\(\Phi(t,x,r)=K(t,x)r^2\).
\end{corollary}

\begin{proof}
Take \(a_s=\Phi(t,x,s\ph_+)\). By \eqref{eq:pointwise},
\(\ph_+\) vanishes near both time endpoints, so that \(a_s\)
equals \(\Phi(t,x,0)\) there. For fixed \(s,\tau\) we have
\(a_s\in W^{1,\infty}(Q)\). In \eqref{eq:split} use
\(V=s\ph_t-s^2|\nabla\ph|^2+a_s\). Only first derivatives of
\(a_s\) enter \eqref{eq:identity}, so weak integration by parts
suffices. For \(i=t,x_1,\ldots,x_n\), the chain rule gives
almost everywhere
\[
\partial_i a_s=(\partial_i\Phi)(t,x,s\ph_+)
 +s(\partial_r\Phi)(t,x,s\ph_+)\mathds{1}_{\{\ph>0\}}\partial_i\ph .
\]
Using \eqref{eq:profile} and \(1+s\ph_+\le2s\xi\), we obtain
\[
 |a_s|\le C_{H_0}s^2\xi^2,\quad
 |\nabla a_s|\le C_{H_0}s^2\lambda\xi^2,\quad
 |(a_s)_t|\le C_{\lambda,H_0}s^2\xi^3/\tau .
\]
Here \(C_{H_0}\) is independent of \(\lambda\). In
\eqref{eq:basic} the contribution of the potential to \(H\) is
\((a_s)_t-2s\nabla\ph\cdot\nabla a_s+\mu a_s\).
After division by \(s^3\xi^3\) its absolute value is bounded by
\[
 C_{H_0}\lambda^2+C_{\lambda,H_0}/(s\tau).
\]
We therefore choose \(\lambda\) first in terms of \(\Om,\om,H_0\),
then \(c_*\) in terms of these quantities and \(\lambda\), as in
Step~4 of the proof of Proposition~\ref{prop:carl}. This proves
\eqref{eq:carl} for the new potential. Since \eqref{eq:coef}
also holds and \(a_s\) is bounded for fixed \(s,\tau\), the proof
of Proposition~\ref{prop:linear} gives the same conclusions for
this potential.

For \(r=\log(2+|y|)\) one has
\[
 \partial_y f(t,x,y)=\Phi(t,x,r)
             +\frac{|y|}{2+|y|}\partial_r\Phi(t,x,r),
\]
including at \(y=0\) by continuity. By \eqref{eq:profile} there
is a constant \(C_2\) depending only on \(H_0\) such that
\[
 |\Phi(t,x,r)|+|\partial_y f(t,x,y)|
      \le C_2\log^2(2+|y|).
\]
Use \(C_2\) in place of \(|K|\) in \eqref{eq:tau} and
\eqref{eq:boundY}. Since \(f(t,x,\cdot)\) is odd, the same
comparison gives the reference solution. The estimates
\eqref{eq:g} and \eqref{eq:interaction} hold uniformly in \(t,x\).
For \(L,L_1\) as in the proof of Lemma~\ref{lem:source}, we use
\[
 |\Phi(t,x,L)-\Phi(t,x,L_1)|
 \le H_0(1+L+L_1)|L-L_1|.
\]
The extra constant is harmless since \(s\ge1\) and \(L+L_1\le Cs\).
This gives \eqref{eq:pointsource}, and the fixed point argument
of Section~\ref{sec:nonlin} completes the proof.
\end{proof}

\subsection{Initial data in \texorpdfstring{\(L^2(\Om)\)}{L²}}

Following Fern\'andez-Cara and Zuazua
\cite[proof of Theorem~1.2, p.~608]{FZ}, we let the uncontrolled
equation evolve for a short time and then apply the result for
bounded data. We quantify this time to retain the dependence of
the control cost on the initial datum.

\begin{corollary}\label{cor:l2}
Let \(f\) be as in Corollary~\ref{cor:general}, which includes
\eqref{eq:f}. For every \(y_0\in L^2(\Om)\) there exists a control
\(u\in L^\infty(Q_{T,\om})\) driving the state to zero at time \(T\)
and satisfying
\[
 \|u\|_{L^\infty(Q_{T,\om})}
 \le \exp\!\left[C\left(1+T^{-1}
             +\big(\log(2+\|y_0\|_2)\big)^{4/3}\right)\right].
\]
Here \(C\) depends only on \(\Om,\om,H_0\). For this control, the
variational solution is unique in the energy class
\[
 C([0,T];L^2(\Om))\cap L^2(0,T;H_0^1(\Om)).
\]
It satisfies \(f(\cdot,\cdot,y)\in L^2(Q_T)\),
\(y_t\in L^2(0,T;H^{-1}(\Om))\) and
\(y\in L^\infty((\varepsilon,T)\times\Om)\)
for every \(0<\varepsilon<T\).
\end{corollary}

\begin{proof}
Let \(S(t)\) be the Dirichlet heat semigroup and take \(C_1\) such that
\(\|S(t)v\|_\infty\le C_1 t^{-n/4}\|v\|_2\) for \(0<t\le1\).
Set \(N=\|y_0\|_2\), \(L_0=\log(2+N)\), and
\[
 B(t)=2 C_1 t^{-n/4}N,\qquad
 c(t)=C_2\log^2(2+B(t)),\qquad
 t_0=\frac{\eta}{1+T^{-1}+L_0^2}.
\]
By \eqref{eq:profile} we may take \(C_2\) so that
\(|\partial_y f(t,x,y)|\le c(t)\) for \(|y|\le B(t)\).
Choose \(0<\eta<1/2\), independently of \(N,T\), so small that
\(\int_0^{t_0}c(t)\dd t\le\log 2\). Indeed,
\(c(t)\le C(1+L_0^2+|\log t|^2)\) for \(0<t\le1\), and
\(t_0(1+L_0^2)\le\eta\). The other term is bounded by
\(\int_0^\eta|\log t|^2\dd t =\eta[(\log\eta)^2-2\log\eta+2]\to0\).

Truncate \(y_0\) at levels \(\pm j\) and denote the result by \(y_{0,j}\).
The function
\[
 V_j(t)=\exp\!\left(\int_0^t c(r)\dd r\right)S(t)|y_{0,j}|
\]
is bounded by both \(2j\) and \(B(t)\) up to \(t_0\). Since
\((\partial_t-\Delta)V_j=c(t)V_j\) and \(f(t,x,0)=0\), the functions
\(V_j,-V_j\) are a super- and a subsolution. Indeed \(|f(t,x,\pm V_j)|\le c(t)V_j\).
Truncate the nonlinearity by constants outside \([-2j,2j]\)
and compare in the energy space, using \(c\in L^2(0,t_0)\).
The truncation is inactive for the resulting uncontrolled solution \(Y_j\)
with \(|Y_j|\le V_j\).

The difference of two such solutions satisfies a linear heat equation
with potential bounded in modulus by \(c(t)\). The energy inequality
and Gronwall's lemma give
\[
 \sup_{0\le t\le t_0}\|Y_j(t)-Y_k(t)\|_2^2+
 \int_0^{t_0}\|\nabla(Y_j-Y_k)\|_2^2\dd t
 \le C\|y_{0,j}-y_{0,k}\|_2^2 .
\]
The estimate
\[
 \|f(\cdot,\cdot,Y_j)-f(\cdot,\cdot,Y_k)\|_{L^2((0,t_0)\times\Om)}
 \le \|c\|_{L^2(0,t_0)}
      \sup_{0\le t\le t_0}\|Y_j(t)-Y_k(t)\|_2
\]
shows that the nonlinear terms are Cauchy in \(L^2\).
Continuity in the state variable identifies their limit along
an almost everywhere convergent subsequence. Passing to the limit
in the weak formulation gives a free solution \(Y\). For each
\(0<t\le t_0\), convergence in \(L^2(\Om)\) at time \(t\)
preserves the bound \(\|Y(t)\|_\infty\le B(t)\).

Apply Corollary~\ref{cor:general} with initial datum \(Y(t_0)\),
time horizon \(T-t_0\) and profile
\[
 \widetilde\Phi(\sigma,x,r)=\Phi(t_0+\sigma,x,r),
 \qquad 0\le\sigma\le T-t_0 .
\]
This profile satisfies \eqref{eq:profile} with the same \(H_0\).
Returning to the original time \(t=t_0+\sigma\), we join the
controlled solution to \(Y\) at their common \(L^2\) trace and
set \(u=0\) before \(t_0\). The cost estimate follows from
\(T-t_0\ge T/2\) and the bounds
\[
 \begin{gathered}
 \log(2+B(t_0))\le C\big(1+L_0+\log(1+T^{-1})\big),\\
 \log^{4/3}(1+T^{-1})\le C(1+T^{-1}).
 \end{gathered}
\]
For uniqueness, the energy space on each time interval \(I\) embeds
in \(L^{2(n+2)/n}(I\times\Om)\) by spatial interpolation and the
\(L^\infty(I;L^2)\) bound. More precisely,
\[
 \|d\|_{L^{2(n+2)/n}(I\times\Om)}^2
 \le C\left(\sup_{t\in I}\|d(t)\|_2^2+
                 \int_I\|\nabla d(t)\|_2^2\dd t\right).
\]
Thus \(f(\cdot,\cdot,y)\) is square integrable, since logarithms
grow more slowly than every positive power. The difference \(d=y_1-y_2\)
for the same control satisfies a linear equation with coefficient
bounded by \(a=C_{H_0}\log^2(2+|y_1|+|y_2|)\in L^{(n+2)/2}(Q_T)\).
On an interval starting at a zero trace, testing by \(d\) bounds
the parenthesized quantity above by
\(C\|a\|_{L^{(n+2)/2}(I\times\Om)}
\|d\|_{L^{2(n+2)/n}(I\times\Om)}^2\).
Partition \([0,T]\) into finitely many intervals on which the
coefficient norm is small enough to absorb this term. Successive
application gives \(d=0\).
\end{proof}

\section{Sharpness in the dissipative case}\label{sec:sharp}

If \(\Om\setminus\overline\om\) contains a ball, the power \(2\)
is sharp for small-time global null controllability in the scale
\eqref{eq:family} with \(K>0\). For the reader's convenience, we give the short comparison
argument for this precise normalization of the logarithm
\cite{AT,LB}.

\begin{prop}\label{prop:sharp}
Suppose that \(\Om\setminus\overline\om\) contains a ball.
Let \(K>0\), \(p>2\) and \(f=f_p\). There exist
\(y_0\in L^\infty(\Om)\) and \(T_*>0\) such that for every
\(0<T\le T_*\) no bounded control drives \(y_0\) to zero at time \(T\).
\end{prop}
\begin{proof}
Translate the origin so that \(B_\rho(0)\Subset
\Om\setminus\overline\om\). Choose \(\alpha>2/(p-2)\) and put
\[
 d(x)=\rho^2-|x|^2,\qquad W(x)=\exp(d(x)^{-\alpha}).
\]
As \(d\downarrow0\),
\[
 |\Delta W|\le C W d^{-2\alpha-2}
       =o\big(W(\log W)^p\big).
\]
Indeed \(\alpha p>2\alpha+2\) and
\(f_p(a-W)\sim-KW(\log W)^p\) as \(d\downarrow0\) for fixed \(a\). Thus for \(a=W(0)+2\) the expression \(\Delta W+f_p(a-W)\)
tends to \(-\infty\) at the boundary of the ball. Fix \(B_0\ge1\)
larger than its supremum. Since \(f_p\) is increasing,
\[
 v(t,x)=a-B_0t-W(x)
 \quad\text{satisfies}\quad v_t-\Delta v+f_p(v)\le0
        \quad\text{in }(0,\infty)\times B_\rho(0).
\]
Take \(y_0\equiv a\) in \(\Om\) and let \(y\) be any bounded
controlled solution on \((0,T)\). Since \(W(x)\to\infty\) as
\(|x|\uparrow\rho\), there is an inner collar of \(\partial B_\rho\)
on which \(v<-\|y\|_{L^\infty(Q_T)}-1\) for \(0\le t\le T\).
Choose \(r\in(\rho/2,\rho)\) with \(\partial B_r\) in this collar.
Then \((v-y)_+\) has zero lateral trace on \(B_r\), and the control
vanishes there. Testing the difference inequality by \((v-y)_+\)
and using monotonicity of \(f_p\) gives
\[
 \|(v-y)_+(t)\|_{L^2(B_r)}^2
 \le \|(v(0)-y_0)_+\|_{L^2(B_r)}^2=0 .
\]
Time regularization justifies this test, and continuity in \(L^2\)
extends the comparison to \(t=T\).

By continuity of \(W\), choose \(0<\delta<\rho/2\) so that
\(W(x)\le W(0)+1/2\) on \(B_\delta\). This ball is independent of
the control. For \(0<T\le T_*=1/B_0\), we have
\(y(T,\cdot)\ge v(T,\cdot)\ge1/2\) almost everywhere on
\(B_\delta\), which rules out \(y(T)=0\) in \(L^2(\Om)\).
\end{proof}

For \(K<0\) the term \(f_p(a-W)\) tends instead to \(+\infty\)
and dominates \(\Delta W\). No finite \(B_0\) makes this construction
a subsolution. Thus the obstruction just proved is specific to the
dissipative sign.

\begin{remark}
The growth bound \(|f(r)|\le C|r|\log^2(2+|r|)\) alone does not
give the cancellation used in Lemma~\ref{lem:source}. Indeed, take
\(f(r)=r\log^2(2+|r|)\sin(\log(2+|r|))\). For \(R_j=e^{2\pi j}\)
and \(c=e^{\pi/2}\), one has
\[
 \frac{f(R_j)}{R_j}\longrightarrow0,\qquad
 \frac{f(cR_j)}{cR_j}\sim(\log R_j)^2 .
\]
Thus no single coefficient \(a_j\) can approximate both quotients
with error \(o((\log R_j)^2)\). In fact \(\partial_r(r^2\sin r)=2r\sin r+r^2\cos r\)
violates \eqref{eq:profile}. The example concerns uniform approximation
on two scales. It gives no obstruction to controllability by other
methods.

We also leave open the optimal dependence on the initial
datum in \eqref{eq:cost}. The exponent \(4/3\)
arises from the interaction with the reference trajectory in
\eqref{eq:interaction} and the gain \(s^{-3/2}\) in the linear
control problem.
\end{remark}

\section*{Use of AI tools}
AI tools were used to assist with language editing, developing the main ideas of some proofs, and mathematical review. The authors take full responsibility for all mathematical results, references, and the final version of the manuscript.

\end{document}